\documentclass[11pt,reqno]{amsart}

\usepackage{amssymb}
\usepackage{mathtools}
\usepackage{enumitem}
\usepackage{booktabs,array}
\usepackage{xcolor}
\usepackage[colorlinks=true,linkcolor=blue,citecolor=blue,urlcolor=blue]{hyperref}

\newtheorem{thm}{Theorem}[section]
\newtheorem{lem}[thm]{Lemma}
\newtheorem{cor}[thm]{Corollary}
\newtheorem{prp}[thm]{Proposition}

\theoremstyle{definition}
\newtheorem{dfn}[thm]{Definition}

\theoremstyle{remark}
\newtheorem{rem}[thm]{Remark}

\newcommand{\R}{\mathbb{R}}
\newcommand{\N}{\mathbb{N}}
\newcommand{\Z}{\mathbb{Z}}
\newcommand{\Ric}{\operatorname{Ric}}
\newcommand{\vol}{\operatorname{vol}}
\newcommand{\Mid}{\operatorname{Mid}}
\newcommand{\tM}{\widetilde M}
\newcommand{\tg}{\tilde g}

\title[Cosmological splitting under timelike ray completeness]{Bartnik's cosmological splitting \\ under timelike ray completeness}

\author[Christian Lange]{Christian Lange}
\address[Christian Lange ]{Ludwig-Maximilians-Universit\"at M\"unchen, Mathematisches Institut\newline\indent Theresienstr. 39, 80333 München, Germany}
\email{lange@math.lmu.de}

\date{22 December 2026}

\begin{document}

\begin{abstract}
Minguzzi, Ohanyan, and Takahashi recently proved Bartnik's cosmological splitting conjecture. We show that the assumption of timelike geodesic completeness in their theorem can be weakened to timelike ray completeness. This condition is strictly weaker in general and, by a Hopf–Rinow-type theorem of Heidenreich and the author, equivalent to finite compactness in the sense of Busemann and Beem for globally hyperbolic spacetimes. In particular, a spatially compact, globally hyperbolic spacetime satisfying the timelike convergence condition that is not a static product contains an incomplete timelike ray. The key observation is that both the volume focusing argument and the construction of calibrated rays in their proof can be based on a single divergence property of the Lorentzian distance. The remaining steps are adapted to finite compactness, and the conclusion follows from Galloway's version of the Lorentzian splitting theorem.
\end{abstract}

\maketitle

\section{Introduction and main results}\label{sec:intro}

In \cite{Ba88} Bartnik conjectured that a timelike
geodesically complete, globally hyperbolic spacetime
with compact Cauchy hypersurfaces that satisfies the
timelike convergence condition splits isometrically
as a static product. This conjecture has recently been
proved by Minguzzi, Ohanyan, and Takahashi
\cite[Theorem~1.1]{MOT26}. An alternative proof was subsequently given by Guo, Wang, and Liu
\cite{GWL26}. The purpose of this note is to show that in the theorem of Minguzzi, Ohanyan, and Takahashi the assumption of timelike geodesic completeness
can be weakened to timelike ray completeness, where
by a timelike ray we mean a future or past inextendible
maximizing timelike geodesic, not necessarily of
infinite proper time.
While timelike geodesic completeness clearly implies
timelike ray completeness, the converse fails in
general by an example of Geroch;
see \cite[Remark~6.13]{BEE96}.

By a Hopf--Rinow type theorem of Heidenreich and Lange
\cite[Theorem~2, Corollary~3]{HL26}, timelike ray
completeness in globally hyperbolic spacetimes is
equivalent to finite compactness, a completeness
condition that goes back to Busemann and Beem
\cite{Be76} and is formulated solely in terms of
the topology, the causal relation, and the Lorentzian
distance; see Definition~\ref{dfn:FC}.
It is this distance-theoretic formulation of
completeness that we use in our proof.

More precisely, we show the following statement.
Here and in the following, we call a globally
hyperbolic spacetime \emph{spatially compact} if
it has a compact Cauchy hypersurface.

\begin{thm}\label{thm:main}
Let $(M,g)$ be a smooth, connected, time-oriented, spatially compact, globally hyperbolic Lorentzian manifold of dimension $n+1\geq 2$ that satisfies the timelike convergence condition, i.e.~$\Ric(v,v)\geq 0$ for all timelike tangent vectors $v$. If $(M,g)$ is timelike ray complete or, equivalently, finitely compact, then it is isometric to a product $(\R\times S,-dt^2+h)$, where $(S,h)$ is a compact, connected Riemannian manifold with $\Ric_h\geq 0$.
\end{thm}

We emphasize that the proof of Theorem~\ref{thm:main}
uses finite compactness directly, as stated in
Definition~\ref{dfn:FC}. The theorem of Heidenreich
and Lange is invoked only to establish the equivalence
with timelike ray completeness. The main theorem
has the following two corollaries. For the definitions
of timelike Cauchy completeness and of the
Conditions~A, A$^*$, and~B, we refer to
\cite{Be76} and \cite[Section~4]{LP26}.

\begin{cor}\label{cor:equiv}
For a spatially compact, globally hyperbolic spacetime that satisfies the timelike convergence condition, the following conditions are equivalent: timelike geodesic completeness, timelike ray completeness, finite compactness, timelike Cauchy completeness in the sense of Beem, Condition~A, Condition~A$^*$, Condition~B, and being isometric to a static product as in Theorem~\ref{thm:main}.
\end{cor}

\begin{cor}\label{cor:sing}
A spatially compact, globally hyperbolic spacetime that satisfies the timelike convergence condition is either isometric to a static product as in Theorem~\ref{thm:main}, or it contains a future or past timelike ray of finite length, i.e.~a future resp.~past inextendible, maximizing timelike geodesic of finite proper time. The second alternative holds if there is a point at which $\Ric(v,v)>0$ for all timelike tangent vectors $v$.
\end{cor}

Corollary~\ref{cor:sing} highlights the geometric significance of the strengthening. Read as a singularity theorem, \cite[Corollary~1.2]{MOT26} provides an incomplete timelike geodesic in every spatially compact, globally hyperbolic spacetime that satisfies the timelike convergence condition and is not a static product. Corollary~\ref{cor:sing} moreover provides an incomplete timelike \emph{ray}, that is, an observer of finite lifetime whose worldline maximizes the proper time between any two of its events. This is in line with the classical singularity theorems, which
typically establish the existence of a causal line or of a causal
ray emanating from a suitable set; see \cite[Section~6.6]{Mi19}. Seen as a statement about completeness,
Theorem~\ref{thm:main} shows that, in the spatially
compact setting under the timelike convergence
condition, timelike ray completeness already implies
timelike geodesic completeness
(Corollary~\ref{cor:equiv}), despite the failure
of this implication in general globally hyperbolic
spacetimes.

As pointed out in \cite{MOT26}, timelike geodesic
completeness enters their proof in two essential ways:
in the volume focusing argument and in ensuring the
completeness of the calibrated rays and their null
lifts. We show that both arguments can be based on
one and the same divergence property of the
Lorentzian distance, namely that the Lorentzian distance
from a point diverges along every future inextendible
causal curve that enters its chronological future,
together with its time dual (Condition~A$^*$).
For the proof, it is therefore convenient to work with
finite compactness, as this divergence property follows
directly from its defining compactness condition;
see Lemma~\ref{lem:diverge}. Wherever completeness is not involved, we rely on the results and
proofs of \cite{MOT26} in the version cited; a detailed comparison
is given in Appendix~\ref{app:audit}.

Before we turn to the proof of Theorem~\ref{thm:main},
we explain how it implies the two corollaries.

\begin{proof}[Proof of Corollary~\ref{cor:equiv} and Corollary~\ref{cor:sing}]
A static product over a compact, and hence complete, Riemannian manifold is timelike geodesically complete. Clearly, timelike geodesic completeness implies timelike ray completeness, and the latter is equivalent to finite compactness by \cite[Theorem~2]{HL26} and its time dual. Since finite compactness in turn implies the product structure by Theorem~\ref{thm:main}, these four conditions are equivalent. Furthermore, in every smooth, globally hyperbolic Lorentzian manifold finite compactness, timelike Cauchy completeness, Condition~B, Condition~A$^*$, and Condition~A are equivalent; see \cite[Theorem~5]{Be76} and \cite[Corollary~4.10]{LP26}. This proves Corollary~\ref{cor:equiv}.

If the spacetime is not a static product, then it
is not timelike ray complete by Theorem~\ref{thm:main},
and hence it contains an incomplete future or past
timelike ray. Finally, in a static product the vector
field $\partial_t$ is parallel, so that
$\Ric(\partial_t,\partial_t)=0$ at every point.
This proves Corollary~\ref{cor:sing}.
\end{proof}

 \textbf{Structure of the paper.}
In Section~\ref{sec:fc} we give a short direct
proof that finite compactness implies
Condition~A$^*$.
In Section~\ref{sec:busemann} we establish the
properties of the Cauchy Busemann functions required
in \cite{MOT26} under finite compactness. In particular,
we construct calibrated rays directly by a limit
curve argument, without passing to the auxiliary
Lorentzian product used in
\cite[Proposition~5.6]{Mi26}.
In Section~\ref{sec:proof} we adapt the remaining
steps of the proof in \cite{MOT26} to finite
compactness and complete the proof of
Theorem~\ref{thm:main} for $n\geq 2$ using
Galloway's version of the Lorentzian splitting
theorem \cite{Ga89}.
Finally, in Section~\ref{sec:two} we reduce the
case of spacetime dimension two to dimension three
by taking the product with a circle.
In Appendix~\ref{app:escape} we show that the escape of timelike
midpoints \cite[Lemma~4.3]{MOT26} remains valid under finite
compactness; this is not needed for the proof of
Theorem~\ref{thm:main}.
Appendix~\ref{app:audit} summarizes the uses of
completeness in \cite{MOT26} and their replacements
under finite compactness.

\textbf{Conventions and notation.}
Throughout, $(M,g)$ denotes a smooth, connected,
time-oriented, globally hyperbolic Lorentzian manifold
of signature $(-,+,\ldots,+)$ and dimension $n+1$.
We write $\ll$ and $\leq$ for the chronological and
causal relations, respectively, and $d$ for the
Lorentzian distance.
We freely use standard results of Lorentzian
causality theory; see \cite{BEE96,On83,Mi19}.
In particular, $d$ is finite and continuous, the
causal relation is closed, and
$J^+(A)\cap J^-(B)$ is compact for compact subsets
$A,B\subset M$.
Any two causally related points can be joined by
a maximizing geodesic, and every maximizing causal
curve is, up to reparametrization, an unbroken geodesic.

We use the limit curve theorem in the following form:
a sequence of future-directed causal curves with
converging initial points, parametrized by arclength
with respect to a complete auxiliary Riemannian metric
and with lengths in this metric tending to infinity,
has a locally uniformly convergent subsequence whose
limit is future inextendible and is maximizing if all
curves of the sequence are. Moreover, every future inextendible
causal curve eventually leaves every compact subset
of $M$.

A \emph{Cauchy hypersurface} is a subset $S\subset M$
that is intersected exactly once by every
inextendible causal curve. In particular, $S$ is
acausal and
$M=I^-(S)\sqcup S\sqcup I^+(S)$.
Any two Cauchy hypersurfaces are homeomorphic, and
$M$ admits smooth Cauchy temporal functions;
see \cite{BS05}.

A \emph{future timelike ray} is a future inextendible
maximizing timelike geodesic
$\gamma\colon[0,L)\to M$ parametrized by proper time.
It is called \emph{complete} if $L=\infty$.
Past timelike rays are defined analogously.
We call $(M,g)$ \emph{timelike ray complete} if all
its future and past timelike rays are complete.
A \emph{timelike line} is an inextendible maximizing
timelike geodesic, and it is called \emph{complete}
if its proper time parameter ranges over all of $\R$.

\begin{dfn}[{\cite{Be76,HL26}}]\label{dfn:FC}
The Lorentzian manifold $(M,g)$ is called \emph{future finitely compact} if the set
\[
K^+_B(p,q)\coloneqq J^+(q)\cap\{x\in M\mid d(p,x)\leq B\}
\]
is compact for all $p,q\in M$ with $p\ll q$ and all $B\geq 0$. It is called \emph{past finitely compact} if the time-dual condition holds, and \emph{finitely compact} if it is both future and past finitely compact.
\end{dfn}

For a formulation of this condition in terms of sequences, we refer to \cite[Definition~4.1]{LP26} and the discussion thereafter.

\section{Finite compactness and
\texorpdfstring{Condition~A$^*$}{Condition A*}}
\label{sec:fc}

The following divergence property of the Lorentzian
distance will replace the two main uses of completeness in
\cite{MOT26}. It is the future part of Condition~A$^*$ as
introduced in \cite[Definition~4.7]{LP26}. For causal
geodesics it is the future part of Condition~A of
Beem \cite{Be76}; see also \cite{Ta26} for Lorentzian
length spaces. Finite compactness implies
Condition~A$^*$ by the arguments in
\cite[Section~4]{LP26}, which apply separately
to the future and past directions.
For the convenience of the reader, we give a short
direct proof.

\begin{lem}\label{lem:diverge}
Assume that $(M,g)$ is future finitely compact. Let $\gamma\colon[0,T)\to M$ be a future inextendible causal curve and let $p\in M$ with $p\ll\gamma(u_0)$ for some $u_0\in[0,T)$. Then $d(p,\gamma(u))\to\infty$ as $u\to T$. In particular, every future timelike ray in $M$ is complete.
\end{lem}

\begin{proof}
By the reverse triangle inequality, the function $u\mapsto d(p,\gamma(u))$ is nondecreasing on $[u_0,T)$. Suppose that it is bounded by some $B\geq 0$. Then $\gamma(u)\in K^+_B(p,\gamma(u_0))$ for all $u\in[u_0,T)$. Since this set is compact by future finite compactness, this contradicts the fact that the future inextendible causal curve $\gamma$ eventually leaves every compact set. The second claim follows since a future timelike ray $\gamma$ satisfies $d(\gamma(0),\gamma(u))=u$ for all $u$ in its domain.
\end{proof}

The midpoint-escape lemma
\cite[Lemma~4.3]{MOT26} also remains valid under
finite compactness, as we show in
Appendix~\ref{app:escape}, although it is not
needed in the proof of Theorem~\ref{thm:main}.

\section{Cauchy Busemann functions under finite compactness}\label{sec:busemann}

In this section we fix a compact Cauchy hypersurface $S\subset M$ and assume that $(M,g)$ is future finitely compact. We do not impose any curvature condition. For a compact subset $A\subset M$ and $x\in M$ we write $d(A,x)\coloneqq\max_{a\in A}d(a,x)$ and $d(x,A)\coloneqq\max_{a\in A}d(x,a)$, and we set $D(x)\coloneqq d(S,x)$.

The Cauchy Busemann function was introduced by Minguzzi in \cite{Mi26} under the assumption of future timelike geodesic completeness. The observation that Lemma~\ref{lem:levels}, \ref{lv:iv}, below only requires the completeness of the future $S$-rays can be found in \cite[Remark~2.5]{Mi26}. If $(M,g)$ is finitely compact in both time directions, then Lemma~\ref{lem:levels} is essentially contained in \cite{LP26}. Indeed, in this case $(M,g)$ satisfies Condition~B by \cite[Corollary~4.10]{LP26}, the level sets $S_s$ of $D$ are the parallel sets of $S$ considered in \cite[Subsection~5.5]{LP26}, which are acausal Cauchy hypersurfaces by \cite[Lemmas~5.16--5.18]{LP26} and satisfy $d(x,y)\leq t-s$ for $x\in S_s$ and $y\in S_t$ by \cite[Lemma~5.22]{LP26}, and $D$ is unbounded along every future inextendible timelike curve by \cite[Proposition~5.21]{LP26}. For the convenience of the reader, we include
a direct proof under future finite compactness,
which also makes explicit where completeness
enters the argument.

\begin{lem}[Distance levels]\label{lem:levels}
The function $D\colon M\to[0,\infty)$ has the following properties.
\begin{enumerate}[label=\textup{(\roman*)},ref=\textup{(\roman*)}]
\item\label{lv:i} $D$ is continuous with $D=0$ on $J^-(S)$ and $D>0$ on $I^+(S)$. Moreover, $D(y)\geq D(x)+d(x,y)$ for all $x\in J^+(S)$ and all $y\in M$ with $x\leq y$.
\item\label{lv:ii} $D$ is strictly increasing along every future-directed causal curve in $J^+(S)$.
\item\label{lv:iii} $D$ tends to infinity along every future inextendible causal curve.
\item\label{lv:iv} For every $s>0$ the set $S_s\coloneqq\{D=s\}$ is a compact Cauchy hypersurface with $I^-(S_s)=\{D<s\}$ and $I^+(S_s)=\{D>s\}$. Moreover, $d(x,y)\leq t-s$ for all $0<s<t$, $x\in S_s$, and $y\in S_t$.
\end{enumerate}
\end{lem}

\begin{proof}
\ref{lv:i} The function $D$ is continuous by compactness of $S$ and continuity of the Lorentzian distance. Furthermore, $D(x)>0$ if and only if $x\in I^+(S)$, and $I^+(S)$ is disjoint from $J^-(S)$. Now let $x\in J^+(S)$ and $y\in M$ with $x\leq y$. We choose $a\in S$ with $a\leq x$ and $d(a,x)=D(x)$, where we take $a=x$ in case of $x\in S$. Then the reverse triangle inequality implies
\[
D(y)\geq d(a,y)\geq D(x)+d(x,y)\,.
\]

\ref{lv:ii} Let $x,y\in J^+(S)$ be distinct points with $x\leq y$. If $x\in S$, then $y\in I^+(S)$ since $S$ is acausal, and hence $D(y)>0=D(x)$. We can thus assume that $x\in I^+(S)$. Let $\sigma$ be a timelike geodesic from some $a\in S$ to $x$ of length $D(x)$ and let $c$ be a causal curve from $x$ to $y$. We have $D(y)\geq D(x)$ by \ref{lv:i}. Suppose that $D(y)=D(x)$. Since the concatenation
of $\sigma$ and $c$ is a causal curve from $a$ to $y$,
we have
\[
D(x)+\ell(c)\leq d(a,y)\leq D(y)=D(x).
\]
Thus, $\ell(c)=0$ and the concatenation is maximizing.
Being maximizing and having positive length, it is
an unbroken timelike geodesic up to reparametrization.
Since $x\neq y$, this forces $\ell(c)>0$,
a contradiction. Hence, $D(y)>D(x)$.

\ref{lv:iii} Let $\gamma$ be a future inextendible causal curve. Since $S$ is a Cauchy hypersurface, the curve $\gamma$ enters $I^+(S)$, say at $\gamma(u_0)$, and we can choose some $a\in S$ with $a\ll\gamma(u_0)$. By Lemma~\ref{lem:diverge} we obtain $D(\gamma(u))\geq d(a,\gamma(u))\to\infty$ towards the future end of $\gamma$.

\ref{lv:iv} Let $s>0$. Along an inextendible causal curve, the function $D$ vanishes up to the intersection point with $S$, and afterwards it is continuous, strictly increasing, and unbounded by \ref{lv:i}, \ref{lv:ii}, and \ref{lv:iii}. Hence, the curve intersects $S_s$ exactly once, i.e.~$S_s$ is a Cauchy hypersurface. In particular, $S_s$ is homeomorphic to $S$
and hence compact. Applying the above observation to an
inextendible timelike curve through a given point yields the
claimed description of $I^\pm(S_s)$.
Finally, the last claim follows from \ref{lv:i}.
\end{proof}

The following proposition collects the properties of
the Cauchy Busemann function established in
\cite[Propositions~3.1, 3.7, 5.6, 5.15 and
Theorem~5.12]{Mi26} that are needed in the proof
of \cite{MOT26}. We show that these properties remain valid under
future finite compactness. While several parts
of the proof follow the arguments in \cite{Mi26},
we obtain the existence of calibrated rays directly
by a limit curve argument, without passing to the auxiliary Lorentzian product
used in \cite[Proposition~5.6]{Mi26}.

Following Minguzzi \cite{Mi26}, for $s>0$ we consider the
continuous function $b_s\colon M\to\R$ defined by
$b_s(x)\coloneqq s-d(x,S_s)$. For a function $u\colon M\to[-\infty,\infty]$, a future-directed causal curve $\alpha$ is called \emph{$u$-calibrated} if $u$ is finite on $\alpha$ and increases along $\alpha$ by the length; cf.~\cite[Section~3]{MOT26}.

\begin{prp}[Cauchy Busemann functions]\label{prp:package}
Let $S\subset M$ be a compact Cauchy hypersurface and assume that $(M,g)$ is future finitely compact. Then we have $b_s\leq b_t$ for all $0<s<t$, and the function
\[
b\coloneqq\sup_{s>0}b_s=\lim_{s\to\infty}b_s\colon M\to(-\infty,\infty]
\]
has the following properties.
\begin{enumerate}[label=\textup{(\roman*)},ref=\textup{(\roman*)}]
\item\label{pk:rush} We have $b\geq D$ on $J^+(S)$, and $b(y)\geq b(x)+d(x,y)$ for all $x,y\in M$ with $x\leq y$.
\item\label{pk:dom} $b$ is continuous as a map to $(-\infty,\infty]$. The set $U\coloneqq\{b<\infty\}$ is non-empty and open, it satisfies $J^-(U)\subset U$, and it intersects every Cauchy hypersurface.
\item\label{pk:ray} Every $p\in U$ is the starting point of a complete future timelike ray $\alpha\colon[0,\infty)\to U$ with $b(\alpha(t))=b(p)+t$ for all $t\geq 0$. We call such a ray a \emph{calibrated ray} from $p$.
\item\label{pk:hor} The set $N\coloneqq\partial U$ is closed and achronal, $b=\infty$ on $N$, and every point of $N$ is the starting point of a future inextendible null geodesic that is contained in $N$.
\end{enumerate}
\end{prp}

The statements \ref{pk:dom}--\ref{pk:hor} contain the assertions (a)--(d) of \cite[Theorem~3.2(1)]{MOT26}, which are quoted there from \cite{Mi26} under the assumption of future timelike geodesic completeness and for a smooth spacelike Cauchy hypersurface $S$. Statement \ref{pk:rush} contains the rushing inequality, which is recalled before that theorem in \cite{MOT26}.

\begin{proof}
We first show monotonicity. Let $0<s<t$. We claim that $d(x,S_t)\leq d(x,S_s)+t-s$ for all $x\in M$. This is clear if $d(x,S_t)=0$. Otherwise, let $\sigma$ be a maximizing geodesic of length $d(x,S_t)$ from $x$ to some point $y\in S_t$. If $x\in J^-(S_s)$, then $\sigma$ intersects $S_s$ in some
point $z$, and we obtain
\[
d(x,S_t)=\ell(\sigma)=d(x,z)+d(z,y)
\leq d(x,S_s)+t-s
\]
by Lemma~\ref{lem:levels}, \ref{lv:iv}.
If $x\in I^+(S_s)$, then $D(x)>s$ and, by
Lemma~\ref{lem:levels}, \ref{lv:i},
\[
d(x,S_t)=\ell(\sigma)\leq D(y)-D(x)<t-s.
\]
Thus, in both cases, $d(x,S_t)\leq d(x,S_s)+t-s$,
which shows that $b_s\leq b_t$.
In particular, $b\geq b_1>-\infty$.
Moreover, as the pointwise supremum of continuous
functions, $b$ is lower semicontinuous.

To prove \ref{pk:rush}, let $x\in J^+(S)$ and $s>D(x)$. Then $d(x,y)\leq s-D(x)$ for all $y\in S_s$ by Lemma~\ref{lem:levels}, \ref{lv:i}, and hence $b_s(x)\geq D(x)$. Now let $x,y\in M$ with $x\leq y$. For all sufficiently large $s$ we have $y\in J^-(S_s)$, and there is some $z\in S_s$ with $y\leq z$ and $d(y,z)=d(y,S_s)$. The reverse triangle inequality then implies $d(x,S_s)\geq d(x,y)+d(y,S_s)$, that is,
\[
b_s(x)+d(x,y)\leq b_s(y)\leq b(y)\,.
\]
Sending $s$ to infinity yields the second claim in \ref{pk:rush}. In particular, we have $J^-(U)\subset U$.

Next, we show that $U$ is non-empty. By the previous step we have $b_k\geq 0$ on $S$ for all $k\in\N$. By monotonicity the sets $Z_k\coloneqq\{x\in S\mid b_k(x)=0\}$, $k\in\N$, thus form a decreasing sequence of compact sets. These sets are non-empty. Indeed, if $a\in S$ and $y\in S_k$ satisfy $d(a,y)=k$, then $b_k(a)\leq 0$. Thus, the intersection $\bigcap_kZ_k$ is non-empty, and $b=0$ on it.

To prove \ref{pk:ray}, let $p\in U$. For all sufficiently large $j\in\N$, let $\alpha_j$ be a maximizing timelike geodesic of length $d(p,S_j)>0$ from $p$ to some point $q_j\in S_j$. Since $D(q_j)=j$, the points $q_j$ leave every compact subset of $M$, so that a subsequence of the curves $\alpha_j$ converges to a future inextendible, maximizing causal curve $\alpha$ starting at $p$. Let $r$ be a point on $\alpha$ and let $r_j$ be points on $\alpha_j$ with $r_j\to r$ as $j\to\infty$. Since $\alpha_j$ maximizes the Lorentzian distance from $p$ to $S_j$, so does its final segment starting at $r_j$. Hence, we have $d(p,S_j)=d(p,r_j)+d(r_j,S_j)$, that is,
\[
b_j(r_j)=b_j(p)+d(p,r_j)\leq b(p)+d(p,r_j)\,.
\]
For fixed $m\leq j$ this implies $b_m(r_j)\leq b(p)+d(p,r_j)$ by monotonicity. Letting $j\to\infty$ and then taking the supremum over $m$, we obtain $b(r)\leq b(p)+d(p,r)$. Together with \ref{pk:rush} we conclude that
\begin{equation}\label{eq:cal}
b(r)=b(p)+d(p,r)<\infty\qquad\text{for every point $r$ on $\alpha$.}
\end{equation}
Being maximizing, the curve $\alpha$ is either a null or a timelike geodesic. If it were null, then $b$ would be constant along $\alpha$ by \eqref{eq:cal}, in contradiction to $b\geq D$ and Lemma~\ref{lem:levels}, \ref{lv:iii}. Thus, $\alpha$ is timelike. If $\alpha$ is parametrized by proper time, then \eqref{eq:cal} reads $b(\alpha(t))=b(p)+t$, and $b(\alpha(t))\geq D(\alpha(t))\to\infty$ towards the future end of $\alpha$ shows that $\alpha$ is defined on $[0,\infty)$. Since $\alpha$ is maximizing, it is a complete future timelike ray, and it is contained in $U$ by \eqref{eq:cal}.

We now show that $U$ is open and that $b$ is continuous. Let $p\in U$, let $\alpha$ be a calibrated ray from $p$, and set $r\coloneqq\alpha(1)$. On $I^-(r)$ we have $b\leq b(r)-d(\cdot,r)<\infty$ by \ref{pk:rush}, with equality at $p$. Hence, the open neighborhood $I^-(r)$ of $p$ is contained in $U$, and $b$ is upper semicontinuous at $p$. Together with the lower semicontinuity of $b$, it follows that $b$ is continuous on the open set $U$ and that it tends to $\infty$ at every point outside of $U$.

Moreover, $U$ intersects every Cauchy hypersurface. Indeed, if $p\in U$, then a past inextendible timelike curve ending at $p$ is contained in $J^-(p)\subset U$. Together with a calibrated ray from $p$ it forms an inextendible causal curve in $U$, which intersects every Cauchy hypersurface. This completes the proof of \ref{pk:dom}.

Finally, we prove \ref{pk:hor}. Since $U$ is open with $I^-(U)\subset U$, its boundary $N$ is closed, achronal, and disjoint from $U$. In particular, $b=\infty$ on $N$. Let $p\in N$, let $(p_j)_{j\in\N}$ be a sequence in $U$ with $p_j\to p$ as $j\to\infty$, and let $\alpha_j$ be a calibrated ray from $p_j$. A subsequence of the curves $\alpha_j$ converges to a future inextendible causal curve $\alpha$ starting at $p$, which is contained in $\overline U$. If $\alpha$ intersected $U$, then we would have $p\in J^-(U)\subset U$, contrary to $p\in N$. Hence, $\alpha$ is contained in $\overline U\setminus U=N$. Since a causal curve that is contained in an achronal set is a null geodesic, the claim follows.
\end{proof}

Note that the construction of the Cauchy Busemann
function uses future finite compactness only
through the future part of Condition~A$^*$,
via Lemma~\ref{lem:levels}, \ref{lv:iii}.

\vspace{0.2cm}
From now on we assume that $(M,g)$ is finitely compact. We write $b^+$, $U^+$, and $N^+$ for the objects provided by Proposition~\ref{prp:package}, and we set $b^-\coloneqq-\hat b$, where $\hat b$ denotes the function provided by Proposition~\ref{prp:package} for the same Cauchy hypersurface $S$ in the time-reversed spacetime. Accordingly, the function $b^-\colon M\to[-\infty,\infty)$ is continuous and satisfies $b^-(y)\geq b^-(x)+d(x,y)$ for all $x\leq y$, the set $U^-\coloneqq\{b^->-\infty\}$ is non-empty and open, it satisfies $J^+(U^-)\subset U^-$, and it intersects every Cauchy hypersurface. Moreover, every $p\in U^-$ is the endpoint of a complete past timelike ray $\eta\colon(-\infty,0]\to U^-$ with $b^-(\eta(t))=b^-(p)+t$ for all $t\leq 0$, which we call a $b^-$-calibrated ray ending at $p$. We further set $N^-\coloneqq\partial U^-$.

In view of Proposition~\ref{prp:package}, the proof
of Minguzzi's criterion for the existence of a
timelike line \cite[Theorem~7.2]{Mi26} carries over
to finitely compact spacetimes without essential
changes. We include the short argument to make
this section self-contained.

\begin{prp}[Line criterion]\label{prp:line}
Assume that $(M,g)$ is finitely compact and let $S\subset M$ be a compact Cauchy hypersurface. If $U^+\cap U^-\neq\emptyset$, then $(M,g)$ contains a complete timelike line.
\end{prp}

\begin{proof}
The function $G\coloneqq b^+-b^-\colon M\to(-\infty,\infty]$ is continuous and finite precisely on $U^+\cap U^-$. Let $q\in U^+\cap U^-$, let $\gamma\colon[0,\infty)\to U^+$ be a $b^+$-calibrated ray from $q$, and let $\eta\colon(-\infty,0]\to U^-$ be a $b^-$-calibrated ray ending at $q$. Both rays are contained in $U^+\cap U^-$ since $J^+(U^-)\subset U^-$ and $J^-(U^+)\subset U^+$. Since $b^+(\gamma(t))=b^+(q)+t$ and $b^-(\gamma(t))\geq b^-(q)+t$, we have $G(\gamma(t))\leq G(q)$ for all $t\geq 0$ and, analogously, $G(\eta(t))\leq G(q)$ for all $t\leq 0$. Moreover, the curve formed by $\eta$ and $\gamma$ intersects $S$. Therefore, we have $\inf_MG=\min_SG<\infty$.

Now let $p\in S$ be a point at which $G$ attains its minimum and choose $\gamma$ and $\eta$ as above with $q=p$. By minimality and the preceding inequalities, we have
$G(\gamma(t))=G(p)$ for all $t\geq 0$ and
$G(\eta(t))=G(p)$ for all $t\leq 0$.
Together with the calibration equalities, this yields
$b^-(\gamma(t))=b^-(p)+t$ for all $t\geq 0$ and
$b^+(\eta(t))=b^+(p)+t$ for all $t\leq 0$. Let $\alpha\colon\R\to M$ be the curve formed by $\eta$ and $\gamma$. Then for all $t_1<t_2$ the length of $\alpha$ restricted to $[t_1,t_2]$ is
\[
t_2-t_1=b^+(\alpha(t_2))-b^+(\alpha(t_1))\geq d(\alpha(t_1),\alpha(t_2))\,.
\]
Hence, $\alpha$ is maximizing and thus an unbroken timelike geodesic that is defined for all values of its proper time parameter, i.e.~a complete timelike line.
\end{proof}

\section{Proof of Theorem~\ref{thm:main} for \texorpdfstring{$n\geq 2$}{n>=2}}\label{sec:proof}

In this section we adapt the remaining steps of the
proof in \cite{MOT26} to finite compactness.
We first show how the focusing theorem follows
directly from Lemma~\ref{lem:diverge}.
For the subsequent results, rather than reproducing
the proofs, we indicate in each case how the
ingredients requiring timelike geodesic completeness
are replaced.
We follow the notation and terminology of
\cite[Sections~1.3 and 4.2]{MOT26}. In particular, $\Sigma$ denotes a smooth spacelike Cauchy hypersurface with future unit normal $\nu$, and $\theta_k$ denotes the null expansion of a spacelike
submanifold $C$ of codimension two along a null normal
vector field $k$, i.e.,
\[
\theta_k=\operatorname{tr}_C g(\nabla_{\cdot}k,\cdot).
\]
For a subset $K\subset\Sigma$, we denote by
$\partial_\Sigma K$ its boundary relative to $\Sigma$. A compact subset $K\subset\Sigma$ is said to have
\emph{smooth boundary near} $p\in\partial_\Sigma K$
if there exist a neighborhood $V$ of $p$ in $\Sigma$
and a smooth function $f\colon V\to\R$ such that
$K\cap V=\{f\leq 0\}$ and $df\neq 0$ on $f^{-1}(0)$.
We call $C\coloneqq V\cap\partial_\Sigma K$ a
\emph{boundary patch} and denote by $m$ its outward
unit normal in $\Sigma$. Note that \cite[Theorem~4.6]{MOT26} is stated in terms of the
inward unit normal $m_{\mathrm{in}}=-m$. 
A \emph{null line} is an inextendible achronal null geodesic.
Note that the first three statements of this section do not
require the existence of a compact Cauchy hypersurface. 

\begin{thm}[Null focusing]\label{thm:focus}
Let $(M,g)$ be a globally hyperbolic spacetime with $n\geq 2$ that satisfies the timelike convergence condition. Let $K\subset\Sigma$ be a compact subset with smooth boundary near a point $p\in\partial_\Sigma K$.
\begin{enumerate}[label=\textup{(\roman*)},ref=\textup{(\roman*)}]
\item\label{fo:i} If $(M,g)$ is future finitely compact and a future inextendible null geodesic starting at $p$ does not intersect $I^+(K)$, then $\theta_{\nu+m}(\partial_\Sigma K)(p)\geq 0$.
\item\label{fo:ii} If $(M,g)$ is past finitely compact and a past inextendible null geodesic starting at $p$ does not intersect $I^-(K)$, then $\theta_{\nu-m}(\partial_\Sigma K)(p)\leq 0$.
\end{enumerate}
\end{thm}

The following argument follows the proof of
\cite[Theorem~4.6]{MOT26}. The essential difference is that the
escape of the midpoint sets is obtained directly from the divergence
of the Lorentzian distance in Lemma~\ref{lem:diverge}.
Alternatively, one can use the proof of
\cite[Theorem~4.6]{MOT26} verbatim with \cite[Lemma~4.3]{MOT26}
replaced by Lemma~\ref{lem:escape}.

Following \cite[Definition~4.1]{MOT26}, for a subset
$E\subset M$ and a point $q\in M$ we denote by
$\Mid(E,q)$ the set of all $z\in M$ for which there
exists some $x\in E$ with
$d(x,z)=d(z,q)=\tfrac12 d(x,q)>0$.
The set $\Mid(q,E)$ is defined analogously.

\begin{proof}
Suppose that the expansion in \ref{fo:i} is negative
and let $\gamma\colon[0,t_*)\to M$ be the future
inextendible null geodesic in the statement.
As in the proof of \cite[Theorem~4.6]{MOT26},
an outward deformation $K_1$ of $K$ with $p$ in its
interior relative to $\Sigma$ yields a set
\[
\Omega\coloneqq I^+(K_1)\setminus I^+(K)
\]
of finite volume by \cite[Lemma~4.5]{MOT26}.

Fix $t_0\in(0,t_*)$ and set $w=\gamma(t_0)$.
By \cite[Lemma~4.4]{MOT26}, we have $w\in I^+(K_1)$.
Choose $e_0\in K_1$ and $r\in M$ with
$e_0\ll r\ll w$, and a non-empty open set $E$
with compact closure in $I^+(e_0)\cap I^-(r)$.
By Lemma~\ref{lem:diverge} and the reverse
triangle inequality,
\[
\inf_{e\in E}d(e,\gamma(t))
\geq d(r,\gamma(t))\to\infty
\qquad\text{as }t\to t_*.
\]
Since every point $z\in\Mid(E,\gamma(t))$ satisfies
$d(e,z)=\tfrac12 d(e,\gamma(t))$ for some $e\in E$,
and since $d$ is bounded on $\overline E\times A$
for every compact subset $A\subset M$,
the sets $\Mid(E,\gamma(t))$ eventually leave
every compact subset of $M$ as $t\to t_*$.

On the other hand, we have
$\Mid(E,\gamma(t))\subset\Omega$ for all $t>t_0$,
since $E\subset I^+(K_1)$ and $\gamma$
does not intersect $I^+(K)$.
Moreover, since $\overline E\subset I^-(r)\subset I^-(\gamma(t))$
for all $t>t_0$, \cite[Lemma~4.2]{MOT26} yields
\[
\vol(\Mid(E,\gamma(t)))
\geq 2^{-(n+1)}\vol(E)>0
\]
for all such $t$.
Since $\vol(\Omega)<\infty$, we can choose a compact
subset $A\subset M$ such that
\[
\vol(\Omega\setminus A)<2^{-(n+1)}\vol(E).
\]
For $t$ sufficiently close to $t_*$, we have
$\Mid(E,\gamma(t))\subset\Omega\setminus A$,
a contradiction.
The second assertion follows by time reversal
and linearity of the expansion in the null normal.
\end{proof}

Thus, in both the focusing argument and the
construction of the Cauchy Busemann functions
in Section~\ref{sec:busemann}, the only completeness
input is the divergence property of the Lorentzian
distance in Lemma~\ref{lem:diverge}, or its
time dual.

\begin{cor}[Boundedness of trapped fronts]\label{cor:trapped}
Let $(M,g)$ be as in Theorem~\ref{thm:focus} and let $K\subset\Sigma$ be a compact domain with smooth boundary. If $(M,g)$ is future finitely compact and $\theta_{\nu+m}<0$ on $\partial_\Sigma K$, then every Cauchy temporal function is bounded from above on $\partial J^+(K)$. If $(M,g)$ is past finitely compact and $\theta_{\nu-m}>0$ on $\partial_\Sigma K$, then every Cauchy temporal function is bounded from below on $\partial J^-(K)$.
\end{cor}

\begin{proof}
This is \cite[Lemma~4.7]{MOT26}, whose proof uses completeness only through \cite[Theorem~4.6]{MOT26}. Replacing the latter by Theorem~\ref{thm:focus} yields the claim.
\end{proof}

\begin{thm}[Null splitting]\label{thm:nullsplit}
Let $(M,g)$ be a finitely compact, globally hyperbolic spacetime with $n\geq 2$ that satisfies the timelike convergence condition, and let $\lambda$ be a null line in $M$. Then the connected components of $\partial I^-(\lambda)$ and of $\partial I^+(\lambda)$ that contain $\lambda$ coincide and form a smooth, closed, achronal, totally geodesic null hypersurface.
\end{thm}

\begin{proof}
The proof of \cite[Theorem~5.1]{MOT26} uses timelike
geodesic completeness only through
\cite[Lemma~5.3]{MOT26}, whose proof in turn uses
completeness only through \cite[Theorem~4.6]{MOT26}.
Replacing the latter by Theorem~\ref{thm:focus},
we obtain \cite[Lemma~5.3]{MOT26} under finite
compactness. All remaining arguments and external
results invoked in \cite[Section~5]{MOT26} are
independent of geodesic completeness.
\end{proof}

For the remainder of this section, we assume that $(M,g)$ satisfies the assumptions of Theorem~\ref{thm:main} with $n\geq 2$. We fix a compact Cauchy hypersurface $S\subset M$, let $b^\pm$, $U^\pm$, and $N^\pm$ be as in Section~\ref{sec:busemann}, and let $\tau$ be a smooth Cauchy temporal function on $M$ with compact, connected level sets $\Sigma_t$. Arguing by contradiction, we suppose that $U^+\cap U^-=\emptyset$.

\begin{lem}[Early cut]\label{lem:cut}
For every sufficiently negative $T$ and every connected component $A$ of $\Sigma_T\cap U^+$, the closure $\overline A$ is a compact smooth domain in $\Sigma_T$ whose boundary is a non-empty finite union of connected, closed, smooth, two-sided hypersurfaces $C_i\subset\Sigma_T\cap N^+$. In addition, $\theta_{\nu+m'}(C_i)=0$, where $m'$ denotes the unit normal of $C_i$ in $\Sigma_T$ pointing into $A$. Moreover, $b^+$ is finite on $A$ and tends to
$+\infty$ at $\partial_{\Sigma_T}A$.
\end{lem}

\begin{proof}
The proof of \cite[Lemma~6.1]{MOT26} uses timelike
geodesic completeness only through
\cite[Theorem~5.1]{MOT26}, which we replace by
Theorem~\ref{thm:nullsplit}.
The proof of \cite[Lemma~6.2]{MOT26} uses completeness
only through \cite[Lemma~6.1 and Theorem~3.2(1)]{MOT26}.
The former remains valid under finite compactness
by the preceding observation, and the latter is
replaced by Proposition~\ref{prp:package} and its
time dual. Thus, the proof carries over unchanged.
\end{proof}

Let $\Sigma$ be a smooth spacelike hypersurface
with future unit normal $\nu$ and let $C\subset\Sigma$
be a non-empty, compact, smooth hypersurface without
boundary.
A \emph{collar of nonpositive expansion} of $C$
in $\Sigma$ is a $C^3$-embedding
$\Psi\colon[0,s_*]\times C\to\Sigma$, $s_*>0$,
with $\Psi_0$ the inclusion, such that
\[
\partial_s\Psi=h\,m_s,\qquad
\theta_{\nu+m_s}(C_s)\leq 0
\]
for all $s\in[0,s_*]$.
Here $C_s\coloneqq\Psi_s(C)$, $m_s$ is the unit
normal of $C_s$ in $\Sigma$ pointing in the
direction of increasing $s$, and
$h\colon[0,s_*]\times C\to(0,\infty)$ satisfies
$h\geq h_0$ for some constant $h_0>0$.

\begin{lem}[Collar of nonpositive expansion]\label{lem:collar}
Let $T$ and $A$ be as in Lemma~\ref{lem:cut}.
Then some connected component $C$ of
$\partial_{\Sigma_T}A$ admits a collar of nonpositive
expansion $\Psi\colon[0,s_*]\times C\to\Sigma_T$
with $C_s\subset A$ for all $s\in(0,s_*]$.
\end{lem}

\begin{proof}
The proof of \cite[Proposition~7.2]{MOT26} uses timelike
geodesic completeness only through
\cite[Lemma~6.2, Lemma~4.7(2), and Theorem~3.2(1)]{MOT26},
which are replaced by Lemma~\ref{lem:cut},
Corollary~\ref{cor:trapped}, and
Proposition~\ref{prp:package} and its time dual,
respectively. The deformation lemma
\cite[Lemma~7.1]{MOT26} does not require any geodesic
completeness assumption. Thus, the proof carries over
unchanged.
\end{proof}

In the following, we consider the product
$\tM\coloneqq M\times\R$ with the Lorentzian metric
$\tg\coloneqq g+dz^2$ and denote the causal relations
of $\tM$ with a tilde.

\begin{lem}[Obstruction to an inward collar]\label{lem:contact}
Let $(M,g)$ be a future finitely compact, globally
hyperbolic spacetime of dimension $n+1\geq 3$
that satisfies the timelike convergence condition
and admits a compact Cauchy hypersurface $S$.
Let $U^+$ and $N^+$ be as above.
Then no smooth spacelike hypersurface $\Sigma\subset M$
admits a collar of nonpositive expansion
with $C_0\subset N^+$ and $C_s\subset U^+$
for all $0<s\leq s_*$.
\end{lem}

\begin{proof}
The proof of \cite[Lemma~8.2]{MOT26} uses future
timelike geodesic completeness only through
\cite[Theorem~3.2(1) and Lemma~3.3]{MOT26}.
The relevant conclusions of the latter are derived
directly in that proof from the continuity of $b^+$,
the fact that $U^+$ is a past set, the rushing
inequality, and the existence of complete calibrated
rays, all of which are provided by
Proposition~\ref{prp:package}.

In particular, the calibrated timelike ray $\alpha$
used therein is complete by
Proposition~\ref{prp:package}, \ref{pk:ray}.
Hence, its lift $\ell(t)=(\alpha(t),z_q+t)$ is an
affinely parametrized null geodesic defined on
$[0,\infty)$.
This ensures that $\ell$ exists sufficiently far to
develop a focal point and extends beyond that point,
as required by \cite[Theorem~6.16(a),(c)]{Mi19}.
All remaining arguments, including the construction
of the lifted collar in \cite[Lemma~8.1]{MOT26},
carry over unchanged.
\end{proof}

We can now complete the proof of our main result in spacetime dimension at least three.
\begin{proof}[Proof of Theorem~\ref{thm:main} for $n\geq 2$]
If $U^+\cap U^-=\emptyset$, then Lemmas~\ref{lem:cut}
and~\ref{lem:collar} provide a collar of nonpositive expansion with
$C_0\subset N^+$ and $C_s\subset A\subset U^+$ for all
$0<s\leq s_*$, whose existence
is excluded by Lemma~\ref{lem:contact}.
Hence, $U^+\cap U^-\neq\emptyset$, and by
Proposition~\ref{prp:line}, $(M,g)$ contains a complete
timelike line. The Lorentzian splitting theorem in the
version of Galloway \cite[p.~373]{Ga89}, which does not
require timelike geodesic completeness of $(M,g)$,
then yields an isometric splitting
$(M,g)\cong(\R\times S',-dt^2+h)$, where $(S',h)$
is a complete Riemannian manifold.
Since the slices $\{t\}\times S'$ are Cauchy
hypersurfaces, $S'$ is compact and connected.
Finally, for every $X\in TS'$ and $a>|X|_h$,
the timelike convergence condition yields
\[
\Ric_h(X,X)
=\Ric_g(a\partial_t+X,a\partial_t+X)\geq 0.
\]
\end{proof}

\section{Spacetime dimension two}\label{sec:two}

In \cite{MOT26}, the case $n=1$ is treated separately
by invoking \cite[Corollary~4]{EG90}.
Here we instead reduce this case to $n=2$ by taking
the product with a circle, thereby avoiding the need
to adapt the argument of Ehrlich and Galloway to
finite compactness.
A similar reduction, by taking the product with a flat
two-torus, appears in \cite[Section~8]{GWL26}.

\begin{lem}\label{lem:circle}
Let $(M,g)$ be a globally hyperbolic spacetime, let $L>0$, and consider $M'\coloneqq M\times(\R/L\Z)$ with the Lorentzian metric $g'\coloneqq g+d\varphi^2$. Then the following statements hold.
\begin{enumerate}[label=\textup{(\roman*)},ref=\textup{(\roman*)}]
\item\label{ci:i} $(M',g')$ is globally hyperbolic, and $S\times(\R/L\Z)$ is a Cauchy hypersurface of $M'$ for every Cauchy hypersurface $S$ of $M$.
\item\label{ci:ii} If $g$ satisfies the timelike convergence condition, then so does $g'$.
\item\label{ci:iii} If $(M,g)$ is future resp.~past finitely compact, then so is $(M',g')$.
\item\label{ci:iv} If $c=(x,\varphi)\colon\R\to M'$ is a complete timelike line, parametrized by proper time, then $\varphi$ is constant and $x$ is a complete timelike line of $M$.
\end{enumerate}
\end{lem}

\begin{proof}
We denote the objects associated with $(M',g')$ by a prime. A curve $(x,\varphi)$ in $M'$ is causal resp.~timelike if and only if $x$ is causal and $|\dot\varphi|\leq\sqrt{-g(\dot x,\dot x)}$ resp.~$|\dot\varphi|<\sqrt{-g(\dot x,\dot x)}$. In particular, the projection of a causal resp.~timelike curve to $M$ is causal resp.~timelike, and a causal curve in $M'$ is not longer than its projection, i.e.~$\ell'(x,\varphi)\leq\ell(x)$.

\ref{ci:i} Since a temporal function on $M$ lifts
to a temporal function on $M'$, the latter is strongly
causal and hence non-imprisoning.
Let $(x,\varphi)$ be an inextendible causal
curve in $M'$. By compactness of $\R/L\Z$, a future
or past endpoint of $x$ would imply imprisonment of
$(x,\varphi)$ in the corresponding time direction,
a contradiction. Hence, $x$ is inextendible and
intersects $S$ exactly once. Thus,
$S\times(\R/L\Z)$ is a Cauchy hypersurface of $M'$,
and $M'$ is globally hyperbolic.

\ref{ci:ii} We have $\Ric_{g'}((v,a),(v,a))=\Ric_g(v,v)$, and $v$ is timelike if $(v,a)$ is.

\ref{ci:iii} Combining a maximizing timelike geodesic
in $M$ with a minimizing geodesic in the circle,
both affinely parametrized on $[0,1]$, we obtain
\[
d(p,q)^2\leq d'(p',q')^2+L^2/4
\]
for all $p'=(p,\varphi_0)$ and $q'=(q,\varphi_1)$
with $d(p,q)>L/2$. Clearly, the inequality also holds
if $d(p,q)\leq L/2$.
Hence, for $p'\ll' r'=(r,\varphi_2)$ and $B\geq 0$,
setting $B_1\coloneqq\sqrt{B^2+L^2/4}$, we see that
$K'^+_B(p',r')$ is a closed subset of the compact set
$K^+_{B_1}(p,r)\times(\R/L\Z)$.
The past case is analogous.

\ref{ci:iv} By the product structure, both $x$ and
$\varphi$ are geodesics. If $\varphi$ were nonconstant,
then there would exist $t_1<t_2$ with
$\varphi(t_1)=\varphi(t_2)$. Replacing $\varphi$ by
this constant on $[t_1,t_2]$ would strictly increase
the length of $c$ without changing its endpoints,
contradicting its maximizing property.
Hence, $\varphi$ is constant and $x$ is parametrized
by proper time. Since every timelike curve in $M$
lifts to a timelike curve of the same length at
constant circle coordinate, the maximizing property
of $c$ implies that $x$ is a complete timelike line.
\end{proof}

\begin{proof}[Proof of Theorem~\ref{thm:main} for $n=1$]
By Lemma~\ref{lem:circle}, \ref{ci:i}--\ref{ci:iii}, the product $M'$ of $M$ with a circle satisfies the assumptions of Theorem~\ref{thm:main} with $n=2$. As shown in Section~\ref{sec:proof}, it thus contains a complete timelike line. By Lemma~\ref{lem:circle}, \ref{ci:iv}, the same holds for $M$, and Galloway's theorem can be applied to $M$ as before.
\end{proof}

We conclude with some remarks on the completeness assumption in Theorem~\ref{thm:main}.

\begin{rem}\label{rem:onesided}
Although several of the preceding results require finite
compactness in only one time direction, this does not suffice
in Theorem~\ref{thm:main}. Indeed, the spacetime
$((0,\infty)\times S,-dt^2+h)$, where $(S,h)$ is a compact
connected Riemannian manifold with $\Ric_h\geq 0$, satisfies
the timelike convergence condition and is future timelike
geodesically complete, and hence future finitely compact,
but past timelike geodesically incomplete.
Since the conclusion of Theorem~\ref{thm:main} implies
timelike geodesic completeness, any condition weaker
than finite compactness that still suffices for splitting
would, within the class of spacetimes considered, be
equivalent to the conditions in Corollary~\ref{cor:equiv}.
\end{rem}

\subsection*{Acknowledgments}
The author thanks Ettore Minguzzi, Argam Ohanyan, and Keita Takahashi
for their comments on a preliminary version of this note.

\subsection*{Use of AI}
The results of this note were developed in interaction with ChatGPT
(OpenAI) and Claude (Anthropic). These tools also assisted in
drafting the manuscript. The author has verified the arguments
given here and the points at which the proofs in \cite{MOT26} use
completeness. For all other steps the note relies on \cite{MOT26}.

\appendix
\section{Escape of timelike midpoints}\label{app:escape}

In this appendix we show that the escape of timelike midpoints
\cite[Lemma~4.3]{MOT26} remains valid under finite compactness.
This is not needed for the proof of Theorem~\ref{thm:main}, since
our proof of Theorem~\ref{thm:focus} argues directly with
Lemma~\ref{lem:diverge}. We first record the following compactness
property.

\begin{lem}\label{lem:compact}
Assume that $(M,g)$ is future finitely compact. Let $(w_j)_{j\in\N}$, $(z_j)_{j\in\N}$, and $(y_j)_{j\in\N}$ be sequences in $M$ such that $w_j\to w$ and $z_j\to z$ as $j\to\infty$ for some $w,z\in M$ with $w\ll z$, such that $z_j\leq y_j$ for all $j\in\N$, and such that $\sup_j d(w_j,y_j)<\infty$. Then the sequence $(y_j)_{j\in\N}$ is contained in a compact subset of $M$.
\end{lem}

\begin{proof}
We choose points $a,b\in M$ with $w\ll a\ll b\ll z$. Since the sets $I^-(a)$ and $I^+(b)$ are open, we have $w_j\ll a$ and $b\ll z_j\leq y_j$ for all sufficiently large $j$. For such $j$ we obtain $y_j\in J^+(b)$ and, by the reverse triangle inequality,
\[
d(a,y_j)\leq d(w_j,y_j)\leq B\coloneqq\sup_i d(w_i,y_i)\,.
\]
Hence, all but finitely many of the points $y_j$ are contained in the compact set $K^+_B(a,b)$, and the claim follows.
\end{proof}

Recall the sets $\Mid(E,q)$ from Section~\ref{sec:proof}.
The following lemma extends
\cite[Lemma~4.3]{MOT26} to finite compactness.
Its proof is a direct application of
Lemma~\ref{lem:compact}.

\begin{lem}[Escape of midpoints]\label{lem:escape}
Assume that $(M,g)$ is future finitely compact. Let $E\subset M$ be a subset with compact closure and let $(q_j)_{j\in\N}$ be a sequence in $M$ that leaves every compact subset of $M$. Suppose that there is some $c>0$ such that $d(x,q_j)\geq c$ for all $x\in E$ and all $j\in\N$. Then for every compact subset $K\subset M$ we have $\Mid(E,q_j)\cap K=\emptyset$ for all sufficiently large $j$. In particular, there is a subsequence of $(q_j)_{j\in\N}$ for which the sets $\Mid(E,q_j)$ are pairwise disjoint. An analogous past statement holds if $(M,g)$ is past finitely compact.
\end{lem}

\begin{proof}
Assume by contradiction that the first claim does not hold for some compact subset $K\subset M$. Then, after passing to a subsequence, there are points $x_j\in E$ and $z_j\in K$ with
\[
d(x_j,z_j)=d(z_j,q_j)=\tfrac12 d(x_j,q_j)\geq c/2
\]
for all $j\in\N$. By compactness we can moreover assume that $x_j\to x$ and $z_j\to z$ as $j\to\infty$. By continuity of the Lorentzian distance, we have $d(x,z)\geq c/2$ and hence $x\ll z$. Furthermore, $z_j\leq q_j$ for all $j$, and the sequence $d(x_j,q_j)=2d(x_j,z_j)$ converges. Therefore, Lemma~\ref{lem:compact}, applied to $(w_j,z_j,y_j)=(x_j,z_j,q_j)$, shows that the sequence $(q_j)_{j\in\N}$ is contained in a compact subset of $M$, a contradiction.

For the second claim, note that $\Mid(E,q_j)$ is contained in the compact set $J^+(\overline E)\cap J^-(q_j)$ for every $j$. Hence, the desired subsequence can be chosen inductively by the first claim.
\end{proof}

In contrast to the proof of \cite[Lemma~4.3]{MOT26},
the above argument uses neither the geodesic
equation nor the exponential map, but only the
topology, the causal relation, and the Lorentzian
distance.

Note that the first conclusion of
Lemma~\ref{lem:escape} in fact characterizes
future finite compactness. Indeed, for an incomplete
future timelike ray $\gamma\colon[0,L)\to M$ and a
sequence $t_j\nearrow L$, the points $\gamma(t_j/2)$
are midpoints of $\gamma(0)$ and $\gamma(t_j)$
and converge to $\gamma(L/2)$.
The claim thus follows from
\cite[Theorem~2]{HL26}.

\clearpage
\section{Uses of completeness in \texorpdfstring{\cite{MOT26}}{MOT}}\label{app:audit}

For ease of comparison with \cite{MOT26},
Table~\ref{tab:audit} summarizes the uses of timelike
geodesic completeness in their proof and indicates
the corresponding replacements under finite
compactness. In particular, both the focusing
argument and the construction of the Cauchy
Busemann functions can be based directly on the
divergence property of the Lorentzian distance
in Lemma~\ref{lem:diverge}. We use \cite[Lemmas~4.2, 4.4, 4.5, 5.2, 7.1, 8.1,
and Theorem~5.4]{MOT26} without changes. None of these statements requires a geodesic
completeness assumption.

\begin{table}[h!]
\centering
\small
\begin{tabular}{@{}>{\raggedright\arraybackslash}p{0.23\textwidth}>{\raggedright\arraybackslash}p{0.40\textwidth}>{\raggedright\arraybackslash}p{0.28\textwidth}@{}}
\toprule
Statement in \cite{MOT26} & Use of completeness & Replacement\\
\midrule
Section~3, levels $S_s$ &
$S_s$ compact Cauchy hypersurface, from
\cite[Theorem~2.4]{Mi26} &
Lemma~\ref{lem:diverge},
Lemma~\ref{lem:levels}\\
Theorem~3.2(1) &
Properties of the Cauchy Busemann functions
quoted from \cite{Mi26} &
Proposition~\ref{prp:package},
based on Lemma~\ref{lem:diverge}\\
Theorem~3.2(2) &
Line criterion from \cite[Theorem~7.2]{Mi26},
Eschenburg's splitting theorem &
Proposition~\ref{prp:line},
Galloway \cite{Ga89}\\
Lemma~3.3 &
Properties of the Cauchy Busemann function,
in particular completeness of calibrated rays &
Proposition~\ref{prp:package};
see proof of Lemma~\ref{lem:contact}\\
Lemma~4.3 &
$\exp_z(\ell v)$ is defined &
Lemma~\ref{lem:escape}
(not needed in the direct proof of
Theorem~\ref{thm:focus})\\
Theorem~4.6 &
only through Lemma~4.3 &
Theorem~\ref{thm:focus},
based directly on Lemma~\ref{lem:diverge}\\
Lemma~4.7 &
only through Theorem~4.6 &
Corollary~\ref{cor:trapped}\\
Lemma~5.3 &
only through Theorem~4.6 &
Proof of Theorem~\ref{thm:nullsplit}\\
Theorem~5.1 & only through Lemma~5.3
& Theorem~\ref{thm:nullsplit}\\
Lemma~6.1 & only through Theorem~5.1 &
Proof of Lemma~\ref{lem:cut}\\
Lemma~6.2 &
only through Lemma~6.1 and Theorem~3.2(1) &
Lemma~\ref{lem:cut}\\
Proposition~7.2 & only through Lemma~6.2, Lemma~4.7(2), and Theorem~3.2(1) & Lemma~\ref{lem:collar}\\
Lemma~8.2 &
Theorem~3.2(1), Lemma~3.3;
sufficient affine extension of the lifted
null geodesic in
\cite[Theorem~6.16(a),(c)]{Mi19} &
Lemma~\ref{lem:contact}\\
Proof of Theorem~1.1, $n\geq 2$ &
Proposition~7.2, Lemma~8.2, Theorem~3.2(2) &
Lemmas~\ref{lem:collar} and~\ref{lem:contact},
Proposition~\ref{prp:line},
Galloway \cite{Ga89}\\
Proof of Theorem~1.1, $n=1$ &
Completeness of the timelike line obtained from
\cite[Corollary~4]{EG90};
Lorentzian splitting theorem &
Section~\ref{sec:two}\\

\bottomrule
\end{tabular}
\vspace{0.2cm}
\caption{Uses of completeness in \cite{MOT26} and their replacements.}\label{tab:audit}
\end{table}

\end{document}